\documentclass[reqno, 12pt]{amsart} 

\usepackage{a4wide}
\usepackage{fmtcount}
\usepackage[expansion=false]{microtype} 
\usepackage{amsfonts,amsthm,amsmath,amssymb,amscd,mathrsfs} 
\allowdisplaybreaks  
\usepackage{latexsym} 
\usepackage{xcolor, color} 
\usepackage[colorlinks=true,linkcolor=blue,citecolor=teal,urlcolor=black]{hyperref} 
\usepackage{graphicx}  
\usepackage{indentfirst} 

\usepackage{mathtools}
\DeclarePairedDelimiter{\norm}{\lVert}{\rVert}

\renewcommand{\MR}[1]{}

\usepackage{lmodern} 
\usepackage{soul}     
\usepackage{wasysym}  

\theoremstyle{plain} 
\newtheorem{Thm}{Theorem}[section] 
\newtheorem{Lem}[Thm]{Lemma}     
\newtheorem{Prop}[Thm]{Proposition}

\theoremstyle{definition}

\theoremstyle{remark}

\numberwithin{equation}{section} 

\newcommand{\beq}{\begin{equation}}            
	\newcommand{\eeq}{\end{equation}}
\newcommand{\ben}{\begin{eqnarray}}         
	\newcommand{\een}{\end{eqnarray}}
\newcommand{\beno}{\begin{eqnarray*}}
	\newcommand{\eeno}{\end{eqnarray*}}

\newcommand{\R}{\mathbb{R}}

\newcommand{\ee}{\mathrm{e}}

\usepackage[
letterpaper,                 
textheight=8.35in,           
headsep=20pt,                
footskip=36pt,               
marginparwidth=0pt,          
marginparsep=0pt,            
left=0.75in, 
right=0.75in
]{geometry}

\title[Stability thresholds for plane Poiseuille flow]{Stability Thresholds for the Two-Dimensional Plane Poiseuille Flow}

\author{
    Xiaokai~Chen$^{1,*}$
}

\thanks{$^{1}$Dalian University of Technology, 
    Dalian 116024, China.}

\thanks{E-mail addresses:
    momoty7@mail.dlut.edu.cn (Xiaokai~Chen)
    }

\thanks{$^{*}$Author to whom correspondence should be addressed.}



\begin{document}

\begin{abstract}
We prove a mode-adapted stability result for the two-dimensional plane
Poiseuille flow.  In the finite channel with Navier-slip boundary conditions,
the streamwise mean is not treated as an external force.  Instead, its free
heat evolution is incorporated into a time-dependent background shear.  A
frozen-time construction, based on uniform Orr--Sommerfeld estimates for
nearby symmetric shears, yields a nonautonomous space-time estimate.  This
removes the loss $\nu^{-2/3}$ attached to the initial mean shear and gives a
$\nu^{5/8}$ stability scale for the oscillatory modes while allowing the
initial mean shear to be as large as $O(\nu^{1/6})$, provided it is even and
small in a sufficiently high one-dimensional Sobolev norm.  The zero mode
generated by the oscillatory modes is only $O(\nu^{3/4})$. 
\end{abstract}

\maketitle

\tableofcontents

\section{Introduction}

\subsection{Transition thresholds and the Poiseuille geometry}

Hydrodynamic stability at large Reynolds number is governed by more than the
spectrum of the linearized operator.  The classical experiments of Reynolds
\cite{R1883}
and the subsequent nonnormal analysis of Kelvin and Orr show that a spectrally
stable laminar flow can undergo large transient amplification.  One
quantitative formulation, introduced in \cite{TTRD1993} and developed in
the modern PDE literature surveyed in \cite{BGM2019}, is the transition
threshold problem: for a specified data norm $X$, determine an exponent
$\gamma=\gamma(X)$ such that
\begin{equation}\label{eq:threshold-definition}
 \norm{u^{\rm in}}_X\leq c\mathrm{Re}^{-\gamma}=c\nu^\gamma
 \quad\Longrightarrow\quad
 \text{global nonlinear stability}.
\end{equation}
The exponent is norm-dependent.  Moreover, a smaller value of $\gamma$ gives a
larger certified basin of attraction when $0<\nu\ll1$.

Plane Poiseuille flow is the simplest parabolic shear and a basic model for
pressure-driven channel flow.  It is also the first nonmonotone shear for which
the critical point changes the mixing scale.  For Couette flow, the mixing
length grows linearly in time and the enhanced-dissipation time is
$O(\nu^{-1/3})$.  For a quadratic critical point, the slow particles near the
critical point give the longer time scale
\begin{equation}\label{eq:poiseuille-ed-scale}
 t_{\rm ED}\simeq\nu^{-1/2},
 \qquad
 \norm{P_{\neq}\omega(t)}_2
 \lesssim \ee^{-c\nu^{1/2}t}\norm{P_{\neq}\omega^{\rm in}}_2.
\end{equation}
The nonlinear problem must combine this enhanced dissipation with inviscid
damping, elliptic recovery of the velocity, and a separate treatment of the
streamwise mean.  The last point is particularly important here: the mean does
not experience mixing and evolves on the heat time scale.

There are also genuine geometric distinctions.  On a finite channel the
Orr--Sommerfeld problem contains boundary conditions and its resolvent depends
on the geometry of the critical point.  On $\mathbb{T}\times\R$, no boundary layer is
present, but the summation of the discrete nonzero $x$-frequencies may produce
a logarithm.  On $\R^2$, arbitrarily small streamwise frequencies introduce a
further low-frequency regime; see \cite{L2025R2}.  Statements made in one of
these settings therefore cannot be transferred to another without changing
the norm or the linear estimate.

\subsection{Known results and the remaining losses}

For two-dimensional Poiseuille flow on $\mathbb{T}\times\R$, Coti Zelati, Elgindi and
Widmayer \cite{CEW2020} proved enhanced dissipation and a
nonlinear threshold with exponent $3/4+$ by a hypocoercive energy method.  Del
Zotto \cite{DZ2023} refined the space--time velocity estimates and
obtained the exponent $2/3+$; in an explicit $L^2$ formulation the smallness
contains the factor $(1+|\log\nu|)^{-1/2}$.  In the finite channel with
Navier-slip boundary conditions, Ding and Lin first obtained the exponent
$3/4$ by resolvent estimates \cite{DL2022}, and then improved it to $2/3$
by adding inviscid-damping estimates \cite{DL2025}.  For general symmetric
shears in a finite channel, the recent work
\cite{CLSZ2025} establishes resolvent, inviscid-damping and
enhanced-dissipation estimates for every profile in its structural class and proves a $2/3$ nonlinear threshold under non-slip boundary conditions.  In the finite-channel part of the present paper, we use only its Navier--slip resolvent estimate and the Euler/packet estimates entering the homogeneous construction; the $S$-condition is verified directly for our frozen profiles in Section \ref{sec:frozen}.  The three-dimensional finite-channel problem
has a different lift-up mechanism; the result of
\cite{CDLZ2023} gives the exponent $7/4$ in an anisotropic Sobolev
space and is not directly comparable with the two-dimensional exponents.

For orientation, the results most directly related to the present paper are
summarized below.  The notation ``$+$'' denotes an arbitrarily small power loss; logarithmic losses at the endpoint are often summarized informally by this notation.
\begin{center}
\small
\begin{tabular}{p{0.22\textwidth}p{0.16\textwidth}p{0.20\textwidth}p{0.32\textwidth}}
\hline
Setting & Certified exponent & Principal linear tool & Feature relevant here\\
\hline
$\mathbb{T}\times\R$, 2-D NS
& $3/4+$ \cite{CEW2020}; $2/3+$ \cite{DZ2023}
& hypocoercivity and modewise space--time estimates
& a low-mode harmonic sum produces the endpoint logarithm\\
$\mathbb{T}\times(-1,1)$, Navier-slip
& $3/4$ \cite{DL2022}; $2/3$ \cite{DL2025}
& Orr--Sommerfeld resolvent and inviscid damping
& the streamwise mean is estimated as part of the forcing\\
finite channel, symmetric shear, non-slip
& $2/3$ \cite{CLSZ2025}
& uniform symmetric-shear resolvent plus boundary correctors
& supplies the fixed-profile linear estimates used here\\
$\R^2$, 2-D NS
& anisotropic stability \cite{L2025R2}
& frequency-dependent hypocoercive energy
& very small $x$-frequencies form a separate regime\\
\hline
\end{tabular}
\end{center}

\subsection{Main results and ideas}

Let $\Omega_c=\mathbb{T}_x\times[-1,1]_y$ and $U_P=(1-y^2,0)$.  With the convention
\[
 u=(\partial_y\phi,-\partial_x\phi),\qquad
 \omega=\partial_yu^1-\partial_xu^2=\Delta\phi,
\]
the perturbation vorticity satisfies
\begin{equation}\label{eq:channel-vorticity}
\left\{
\begin{aligned}
 &\partial_t\omega-\nu\Delta\omega+(1-y^2)\partial_x\omega
       +2\partial_x\phi=-\nabla\cdot(u\omega),\\
 &\Delta\phi=\omega,\qquad
   \phi(t,x,\pm1)=\omega(t,x,\pm1)=0.
\end{aligned}
\right.
\end{equation}
The homogeneous Navier-slip condition is imposed on the perturbation velocity:
\[
 u^2(t,x,\pm1)=0,\qquad \partial_yu^1(t,x,\pm1)=0.
\]
Write
\[
 f=\sum_{k\in\mathbb{Z}}f_k(y)\ee^{ikx},\qquad
 P_0 f=f_0,\qquad P_{\neq} f=f-f_0,\qquad
 \Delta_k=\partial_y^2-k^2.
\]

Assume that
\begin{equation}\label{eq:galilean}
  \int_{-1}^1 u_0^{1,\rm in} (y)\,\mathrm{d} y=0.
\end{equation}
Let $A$ be the free Neumann heat evolution
\begin{equation}\label{eq:A-heat}
 \partial_tA-\nu\partial_y^2A=0,\qquad
 \partial_yA(t,\pm1)=0,\qquad A(0)= u_0^{1,\rm in},
\end{equation}
and define the time-dependent reference shear
\begin{equation}\label{eq:dynamic-profile}
  V(t,y)=1-y^2+A(t,y).
\end{equation}
We split the actual mean velocity as
\begin{equation}\label{eq:mean-remainder}
  u_0^{1}=A+r,\qquad \zeta=\partial_yr.
\end{equation}
Thus $r|_{t=0}=\zeta|_{t=0}=0$.  The free initial mean is contained in $V$; only the
Reynolds-stress-generated mean $r$ remains in the nonlinear estimates.

For $k\neq0$, we use the Fourier-adapted Sobolev norm
\begin{equation*}
	\|f\|_{H_k^4}^2
	:=
	\sum_{j=0}^4
	\|(\partial_y,|k|)^j f\|_{L_y^2}^2.
\end{equation*} 
For the homogeneous linear problem we use the second-order Navier-slip compatibility class
\begin{equation*}
 \mathcal D_k^4
 :=\left\{f\in H^4(-1,1):
 f(\pm1)=0,
 \quad \Delta_k f(\pm1)=0\right\}.
\end{equation*}
The second trace is the order-one parabolic compatibility condition: at the wall the homogeneous vorticity equation reduces to $\partial_tw=\nu\Delta_kw$.

\begin{Thm} \label{thm:channel-main}
Fix $m\geq6$.  There exist $\nu_0,\varepsilon_0,c,C>0$, depending only on $m$ and the fixed structural constants of the channel problem, with the following property.  Let
$0<\nu\leq\nu_0$.  Assume that the initial perturbation is smooth and
compatible with the Navier-slip boundary condition (in particular, $\omega_k^{\rm in}\in\mathcal D_k^4$ for every $k\neq0$), that $u_0^{1,\rm in}$ is even, satisfies \eqref{eq:galilean}, and obeys the Neumann compatibility conditions $\partial_y^{2j+1} u_0^{1,\rm in} (\pm1)=0$ whenever $2j+1\leq m-1$, and
that
\begin{equation}\label{eq:channel-smallness}
  \sum_{k\neq0}\norm{\omega_k^{\rm in}}_{H_k^4}\leq\varepsilon_0\nu^{5/8},
  \qquad
  \norm{u_0^{1,\rm in}}_{H_y^m}\leq\varepsilon_0\nu^{1/6}.
\end{equation}
Then the solution is global.  The nonzero modes satisfy
\begin{equation}\label{eq:channel-ED}
 \sum_{k\neq0}\norm{\omega_k(t)}_{L_y^2}
 \leq C\ee^{-c\nu^{1/2}t}\sum_{k\neq0}\norm{\omega_k^{\rm in}}_{H_k^4},
 \qquad t\geq0,
\end{equation}
and the mean decomposes as in \eqref{eq:mean-remainder}, with
\begin{equation}\label{eq:channel-mean-conclusion}
 \sup_{t\geq0}\norm{A(t)}_{H_y^m}\leq C \norm{u_0^{1,\rm in}}_{H_y^m},
 \qquad
 \norm{\zeta}_{L_t^\infty L_y^2}
 \leq C\nu^{-1/2} \big(\sum_{k\neq0} \norm{\omega_k^{\rm in}}_{H_k^4}\big)^2.
\end{equation}
\end{Thm}

\section{Frozen and nonautonomous estimates in the finite channel}
\label{sec:frozen}

For an even shear $W$ on $[-1,1]$, consider
\begin{equation}\label{eq:frozen-equation}
\left\{
\begin{aligned}
 &\partial_t w-\nu\Delta_kw+ikWw-ikW''\psi=-ikF^1-\partial_yF^2,\\
 &\Delta_k\psi=w,\quad \psi(t,\pm1)=w(t,\pm1)=0.
\end{aligned}
\right.
\end{equation}
For $\delta>0$ and $m\geq6$, let $\mathcal S_\delta$ be the set of even profiles satisfying
\begin{equation}\label{eq:profile-class}
 \norm{W-(1-y^2)}_{H_y^m}\leq\delta,
 \qquad -W''\geq1,
 \qquad \norm{W}_{H_y^m}\leq C(m).
\end{equation}
For $k\neq0$, denote $a_k=\min\{\nu^{-1/4}|k|^{3/4},\nu^{-1/2}\}$ and $b_k= |k|^{-1} a_k$. A direct split at $|k|=\nu^{-1/3}$ gives
\begin{equation}\label{eq:ab-critical}
 a_kb_k\lesssim\nu^{-2/3},
 \quad a_k\leq\nu^{-1/2},
\end{equation}
and, for $\sigma_*=c_*\nu^{1/2}$ with $c_*>0$,
\begin{equation}\label{eq:ab-extra}
(\nu+\sigma_*)b_k^2\lesssim1.
\end{equation}
We use the Fourier-adapted dual norm
\begin{equation}\label{eq:Hminus-k}
 \norm{G}_{H^{-1}_k}
 :=\sup_{\varphi\in H_0^1(-1,1)\setminus\{0\}}
 \frac{|\langle G,\varphi\rangle|}
 {(\norm{\partial_y\varphi}_{L_y^2}^2+|k|^2\norm{\varphi}_{L_y^2}^2)^{1/2}}.
\end{equation}
Thus, by integration by parts and Cauchy--Schwarz,
\begin{equation}\label{eq:Hminus-flux}
 \norm{ikF^1+\partial_yF^2}_{H^{-1}_k}
 \leq \norm{(F^1,F^2)}_{L_y^2}.
\end{equation}
For $I=[s,T]$, define
\begin{align}
 \mathfrak E_k(I;w)={}&
 \norm{\ee^{\sigma_*(t-s)}w}_{L_t^\infty(I;L_y^2)}
 +(\nu|k|)^{1/4}\norm{\ee^{\sigma_*(t-s)}w}_{L_t^2(I;L_y^2)}
 \notag\\
 &+\nu^{1/2}|k|\norm{\ee^{\sigma_*(t-s)}w}_{L_t^2(I;L_y^2)}
 +|k|^{1/2}\norm{\ee^{\sigma_*(t-s)}u_k}_{L_t^2(I;L_y^2)},
\label{eq:frozen-E}
\end{align}
where $u_k=(\partial_y\psi,-ik\psi)$.

\subsection{The frozen estimate}

We use two results from \cite{CLSZ2025}: the Navier--slip resolvent bounds in Proposition~3.18 and the Euler/packet estimates in Appendix~C and Section~6.2, specifically (C.2)--(C.9), (6.12), (6.16)--(6.18), and (6.28)--(6.29).  These estimates apply uniformly to the profiles in \eqref{eq:profile-class}.  Indeed, if $U(y)=W(0)-W(y)$, then $U$ is even, $U\in C^4[-1,1]$, and $U''=-W''\geq1$; moreover, the relevant $C^4$ bounds are uniform by the one-dimensional Sobolev embedding.  Hence $U$ satisfies the $S$-condition of \cite{CLSZ2025} with constants independent of $W\in\mathcal S_{\delta_*}$ after $\delta_*>0$ is fixed sufficiently small.

\begin{Prop}\label{prop:homogeneous-navier}
There exist $\delta_*,\nu_0,c_*,C>0$ such that, for every $W\in\mathcal S_{\delta_*}$, $0<\nu\leq\nu_0$, $k\neq0$, and $w^{\rm in}\in\mathcal D_k^4$, the solution of
\begin{equation}\label{eq:homogeneous-navier}
\left\{
\begin{aligned}
 &\partial_tw-\nu\Delta_kw+ikWw-ikW''\psi=0,\\
 &\Delta_k\psi=w,\quad
 \psi(t,\pm1)=w(t,\pm1)=0,\quad w(0)=w^{\rm in},
\end{aligned}
\right.
\end{equation}
satisfies
\begin{equation}\label{eq:homogeneous-navier-estimate}
 \mathfrak E_k([0,\infty);w)\leq C\norm{w^{\rm in}}_{H_k^4}.
\end{equation}
\end{Prop}

\begin{proof}
Let $\alpha=|k|$ and $U=W(0)-W$, then $W''=-U''$. The phase transformation
\[
	w(t,y)=e^{-ikW(0)t}\widetilde w(t,y),
	\qquad
	\psi(t,y)=e^{-ikW(0)t}\widetilde\psi(t,y),
\]
reduces $\eqref{eq:homogeneous-navier}_1$ to
\[
	\partial_t\widetilde w-\nu\Delta_\alpha\widetilde w
	-ikU\widetilde w+ikU''\widetilde\psi=0.
\]
If $k<0$, this already has the form below with $\alpha=|k|$; if $k>0$, taking the complex conjugate gives the same form. Thus, in either case, it suffices to consider
\begin{equation}\label{eq:homogeneous-navier-1}
\left\{
\begin{aligned}
 &\partial_t\omega-\nu\Delta_\alpha\omega
	+i\alpha U\omega-i\alpha U''\phi=0,\\
 &\Delta_\alpha\phi=\omega,\quad
 \phi(\pm1)=\omega(\pm1)=0,\quad w(0)=w^{\rm in}.
\end{aligned}
\right.
\end{equation}
Choose a sufficiently large constant \(K_0\geq1\), depending only on the uniform bounds of the shear profile, and then decrease \(\nu_0>0\) if necessary. We below distinguish the regimes
\[
1\leq\alpha\leq K_0\nu^{-1/3}
\quad\text{and}\quad
\alpha\geq K_0\nu^{-1/3}.
\]

\medskip
\noindent\underline{\bf Case I: $1\leq\alpha\leq K_0\nu^{-1/3}$.} Assume first that $1\leq\alpha\leq K_0\nu^{-1/3}$. We decompose the solution as
\[
	\omega=\omega^{(1)}+\omega^{(2)},
	\qquad
	\phi=\phi^{(1)}+\phi^{(2)},
\]
where \((\omega^{(1)},\phi^{(1)})\) is the principal packet constructed from the Euler evolution and \((\omega^{(2)},\phi^{(2)})\) is a zero-initial-data correction.

\medskip
\noindent\textit{\bf Step 1. Estimate of the principal packet.}
Let \((\omega^{(0)},\phi^{(0)})\) solve the corresponding linearized Euler equation
\begin{equation*}
    \left\{\begin{aligned}
        &\partial_t\omega^{(0)}
	+i\alpha U\omega^{(0)}
	-i\alpha U''\phi^{(0)}=0,\\
    &\Delta_\alpha\phi^{(0)}=\omega^{(0)},
	\quad
	\phi^{(0)}(t,\pm1)=0,
	\quad
	\omega^{(0)}(0)=w^{\rm in}.
    \end{aligned}
    \right.
\end{equation*}
By \(w^{\rm in}(\pm1)=0\), we have $\omega^{(0)}(t,\pm1)=0$ for all $t\geq0$. Following the homogeneous packet construction in \cite[Section~6.2]{CLSZ2025}, one defines
\[
	g(t,y)
	:=
	\exp\left[
	-\nu\alpha^2\left(\frac13(U'(y))^2t^3+t\right)
	-(\nu\alpha)^{1/2}t
	\right],
\]
and
\[
	\omega^{(1)}=g\omega^{(0)},
	\qquad
	\Delta_\alpha\phi^{(1)}=\omega^{(1)},
	\qquad
	\phi^{(1)}(t,\pm1)=0.
\]
Noting \(g(0,y)=1\) and \(\omega^{(0)}(t,\pm1)=0\), we have $\omega^{(1)}(0)=w^{\rm in}$ and $\omega^{(1)}(t,\pm1)=0$. Thus \(\omega^{(1)}\) already has the correct initial datum and the correct Navier--slip vorticity trace.

Introduce $\eta^{(1)}= (\partial_y+i\alpha U't)\omega^{(1)}$, $\phi_{\rm err}=g\phi^{(0)}-\phi^{(1)}$ and $u^{(1)}=(\partial_y\phi^{(1)},-i\alpha\phi^{(1)})$. The packet estimates \cite[(6.16)--(6.18), (6.28)--(6.29)]{CLSZ2025} imply, for some uniform \(\varepsilon>0\),
\begin{align}
	\alpha^{1/2}
	\left\|\ee^{\varepsilon(\nu\alpha)^{1/2}t}u^{(1)}\right\|_{L_t^2L_y^2}
	+
	(\nu\alpha)^{1/4}
	\left\|\ee^{\varepsilon(\nu\alpha)^{1/2}t}\omega^{(1)}\right\|_{L_t^2L_y^2}
	&\lesssim
	\|w^{\rm in}\|_{H_\alpha^4},
	\label{eq:packet-principal}\\
	\left\|\ee^{\varepsilon(\nu\alpha)^{1/2}t}\eta^{(1)}\right\|_{L_t^2L_y^2}
	&\lesssim
	\nu^{-1/2}\|w^{\rm in}\|_{H_\alpha^4},
	\label{eq:packet-eta}\\
	\left\|\ee^{\varepsilon(\nu\alpha)^{1/2}t}tU'\eta^{(1)}\right\|_{L_t^2L_y^2}
	&\lesssim
	\nu^{-5/8}\alpha^{-1/2}\|w^{\rm in}\|_{H_\alpha^4},
	\label{eq:packet-teta}\\
	\left\|\ee^{\varepsilon(\nu\alpha)^{1/2}t}
	(\partial_y,\alpha)\phi_{\rm err}\right\|_{L_t^2L_y^2}
	&\lesssim
	\nu^{1/4}\|w^{\rm in}\|_{H_\alpha^4},
	\label{eq:packet-phierr}\\
	\left\|\ee^{\varepsilon(\nu\alpha)^{1/2}t}
	(\nu\alpha)^{1/2}t\omega^{(1)}\right\|_{L_t^2L_y^2}
	&\lesssim
	\nu^{-1/4}\alpha^{-1/4}\|w^{\rm in}\|_{H_\alpha^4}.
	\label{eq:packet-tomega}
\end{align}

\medskip
\noindent\textit{Step 2. Equation satisfied by the principal packet.}
We now compute the error of \((\omega^{(1)},\phi^{(1)})\) in the viscous equation. Let
\[
	\mathcal L_\alpha(\omega,\phi)
	:=
	\partial_t\omega-\nu\Delta_\alpha\omega
	+i\alpha U\omega-i\alpha U''\phi,
	\qquad
	\Delta_\alpha\phi=\omega.
\]
Since
\[
	\frac{\partial_tg}{g}
	=
	-\nu\alpha^2(U')^2t^2
	-\nu\alpha^2
	-(\nu\alpha)^{1/2},
\]
the Euler equation for \((\omega^{(0)},\phi^{(0)})\) gives
\begin{equation}\label{eq:packet-first-computation}
	\mathcal L_\alpha(\omega^{(1)},\phi^{(1)})
	=
	-\nu\partial_y^2\omega^{(1)}
	-\nu\alpha^2(U')^2t^2\omega^{(1)}
	-(\nu\alpha)^{1/2}\omega^{(1)}
	+i\alpha U''\phi_{\rm err}.
\end{equation}
Using 
\[
	\partial_y^2\omega^{(1)}
	=
	\partial_y\eta^{(1)}
	-i\alpha U't\eta^{(1)}
	-i\alpha U''t\omega^{(1)}
	-\alpha^2(U')^2t^2\omega^{(1)}
\]
and $(\nu\alpha)^{1/2}\omega^{(1)}
	=
	(\nu\alpha)^{1/2}\partial_y^2\phi^{(1)}
	-(\nu\alpha)^{1/2}\alpha^2\phi^{(1)}$, we rewrite \eqref{eq:packet-first-computation} as
\begin{equation*}
	\mathcal L_\alpha(\omega^{(1)},\phi^{(1)})=-R,
\end{equation*}
where
\begin{align*}
	R:={}&
	\partial_y\left(
	\nu\eta^{(1)}
	+(\nu\alpha)^{1/2}\partial_y\phi^{(1)}
	\right)
	+i\alpha\left(
	i(\nu\alpha)^{1/2}\alpha\phi^{(1)}
	\right)
	\notag\\
	&-i\nu\alpha U't\eta^{(1)}
	-i\nu\alpha U''t\omega^{(1)}
	-i\alpha U''\phi_{\rm err}.
\end{align*}
Notice that \(\phi_{\rm err}(\pm1)=0\), so \(U''\phi_{\rm err}\in H^1_{\alpha,0}\). We now estimate the parts of $R$ separately.  By \eqref{eq:packet-principal} and \eqref{eq:packet-eta}, we have
\begin{align*}
	\left\|
	\ee^{\varepsilon(\nu\alpha)^{1/2}t}
	\left(
	\nu\eta^{(1)}
	+(\nu\alpha)^{1/2}\partial_y\phi^{(1)}
	\right)
	\right\|_{L_t^2L_y^2}
	&\lesssim
	\nu^{1/2}\|w^{\rm in}\|_{H_\alpha^4},
	\notag\\
	\left\|
	\ee^{\varepsilon(\nu\alpha)^{1/2}t}
	(\nu\alpha)^{1/2}\alpha\phi^{(1)}
	\right\|_{L_t^2L_y^2}
	&\lesssim
	\nu^{1/2}\|w^{\rm in}\|_{H_\alpha^4}.
\end{align*}
Thus, using the Fourier-adapted \(H^{-1}\) estimate, we obtain
\begin{equation}\label{eq:packet-Hminus-total}
	\left\|
	\ee^{\varepsilon(\nu\alpha)^{1/2}t}
	\left[
	\partial_y\left(
	\nu\eta^{(1)}
	+(\nu\alpha)^{1/2}\partial_y\phi^{(1)}
	\right)
	+i\alpha\left(
	i(\nu\alpha)^{1/2}\alpha\phi^{(1)}
	\right)
	\right]
	\right\|_{L_t^2H_\alpha^{-1}}
	\lesssim
	\nu^{1/2}\|w^{\rm in}\|_{H_\alpha^4}.
\end{equation}
For the \(L^2\)-forcing, \eqref{eq:packet-teta} gives
\[
	\left\|
	\ee^{\varepsilon(\nu\alpha)^{1/2}t}
	\nu\alpha U't\eta^{(1)}
	\right\|_{L_t^2L_y^2}
	\lesssim
	\nu^{3/8}\alpha^{1/2}\|w^{\rm in}\|_{H_\alpha^4}.
\]
Moreover, \eqref{eq:packet-tomega} yields
\[
	\left\|
	\ee^{\varepsilon(\nu\alpha)^{1/2}t}
	t\omega^{(1)}
	\right\|_{L_t^2L_y^2}
	\lesssim
	\nu^{-3/4}\alpha^{-3/4}
	\|w^{\rm in}\|_{H_\alpha^4},
\]
and hence
\[
	\left\|
	\ee^{\varepsilon(\nu\alpha)^{1/2}t}
	\nu\alpha U''t\omega^{(1)}
	\right\|_{L_t^2L_y^2}
	\lesssim
	\nu^{1/4}\alpha^{1/4}
	\|w^{\rm in}\|_{H_\alpha^4}.
\]
These imply
\begin{equation}\label{eq:packet-L2-forcing}
	\left\|
	\ee^{\varepsilon(\nu\alpha)^{1/2}t}
	\left(
	\nu\alpha U't\eta^{(1)}
	+\nu\alpha U''t\omega^{(1)}
	\right)
	\right\|_{L_t^2L_y^2}
	\lesssim
	\left(
	\nu^{3/8}\alpha^{1/2}
	+\nu^{1/4}\alpha^{1/4}
	\right)
	\|w^{\rm in}\|_{H_\alpha^4}.
\end{equation}
Finally, by \eqref{eq:packet-phierr} and the uniform \(C^1\)-bound on \(U''\),
\begin{equation}\label{eq:packet-H1-forcing}
	\left\|
	\ee^{\varepsilon(\nu\alpha)^{1/2}t}
	\alpha U''\phi_{\rm err}
	\right\|_{L_t^2H_\alpha^1}
	\lesssim
	\nu^{1/4}\alpha
	\|w^{\rm in}\|_{H_\alpha^4}.
\end{equation}

\medskip
\noindent\textit{Step 3. Estimate of the correction.}
Let \((\omega^{(2)},\phi^{(2)})\) solve
\begin{equation}\label{eq:packet-correction-equation}
\left\{
\begin{aligned}
	&\mathcal L_\alpha(\omega^{(2)},\phi^{(2)})=R,\\
	&\Delta_\alpha\phi^{(2)}=\omega^{(2)},\quad \phi^{(2)}(t,\pm1)=\omega^{(2)}(t,\pm1)=0,\quad \omega^{(2)}(0)=0.
\end{aligned}
\right.
\end{equation}
Conjugating $\eqref{eq:packet-correction-equation}_1$ by \(\ee^{\varepsilon(\nu\alpha)^{1/2}t}\) and taking the Fourier transform in time reduces the equation above to the Navier--slip Orr--Sommerfeld equation in Proposition~3.18 of \cite{CLSZ2025}, with the additional scalar shift $-\varepsilon(\nu\alpha)^{1/2}$. After decreasing \(\varepsilon>0\) if necessary, this shift satisfies the admissibility condition in Proposition~3.18.

We apply the \(H^{-1}\)-resolvent estimate to \eqref{eq:packet-Hminus-total}, the \(L^2\)-resolvent estimate to \eqref{eq:packet-L2-forcing}, and the \(H^1\)-resolvent estimate to \eqref{eq:packet-H1-forcing}.  For the velocity this gives
\begin{align*}
	\| \ee^{\varepsilon(\nu\alpha)^{1/2}t}u^{(2)}\|_{L_t^2L_y^2}
	\lesssim{}&
	\nu^{-1/2}\alpha^{-1/2}\nu^{1/2}
	\|w^{\rm in}\|_{H_\alpha^4}\\
	&+
	\nu^{-1/4}\alpha^{-3/4}
	\left(
	\nu^{3/8}\alpha^{1/2}
	+\nu^{1/4}\alpha^{1/4}
	\right)
	\|w^{\rm in}\|_{H_\alpha^4}\\
	&+
	\alpha^{-1}\nu^{1/4}\alpha
	\|w^{\rm in}\|_{H_\alpha^4}
\end{align*}
which implies
\begin{equation}\label{eq:packet-correction-u}
	\alpha^{1/2}
	\| \ee^{\varepsilon(\nu\alpha)^{1/2}t}u^{(2)}\|_{L_t^2L_y^2}
	\lesssim
	\|w^{\rm in}\|_{H_\alpha^4}.
\end{equation}
Similarly, we have
\begin{align*}
	\| \ee^{\varepsilon(\nu\alpha)^{1/2}t}\omega^{(2)}\|_{L_t^2L_y^2}
	\lesssim{}&
	\nu^{-3/4}\alpha^{-1/4}\nu^{1/2}
	\|w^{\rm in}\|_{H_\alpha^4}\\
	&+
	\nu^{-1/2}\alpha^{-1/2}
	\left(
	\nu^{3/8}\alpha^{1/2}
	+\nu^{1/4}\alpha^{1/4}
	\right)
	\|w^{\rm in}\|_{H_\alpha^4}\\
	&+
	\nu^{-1/4}\alpha^{-3/4}\nu^{1/4}\alpha
	\|w^{\rm in}\|_{H_\alpha^4}.
\end{align*}
This implies
\begin{equation}\label{eq:packet-correction-w}
	(\nu\alpha)^{1/4}
	\| \ee^{\varepsilon(\nu\alpha)^{1/2}t}\omega^{(2)}\|_{L_t^2L_y^2}
	\lesssim
	\|w^{\rm in}\|_{H_\alpha^4}.
\end{equation}
Combining \eqref{eq:packet-correction-u} and \eqref{eq:packet-correction-w}, we obtain
\begin{equation}\label{eq:packet-correction}
	\alpha^{1/2}
	\| \ee^{\varepsilon(\nu\alpha)^{1/2}t}u^{(2)}\|_{L_t^2L_y^2}
	+
	(\nu\alpha)^{1/4}
	\| \ee^{\varepsilon(\nu\alpha)^{1/2}t}\omega^{(2)}\|_{L_t^2L_y^2}
	\lesssim
	\|w^{\rm in}\|_{H_\alpha^4}.
\end{equation}
Combining \eqref{eq:packet-principal} and \eqref{eq:packet-correction}, we obtain
\begin{equation}\label{eq:packet-full-L2}
	\alpha^{1/2}
	\| \ee^{\varepsilon(\nu\alpha)^{1/2}t}u\|_{L_t^2L_y^2}
	+
	(\nu\alpha)^{1/4}
	\| \ee^{\varepsilon(\nu\alpha)^{1/2}t}\omega\|_{L_t^2L_y^2}
	\lesssim
	\|w^{\rm in}\|_{H_\alpha^4}.
\end{equation}
Due to \(\alpha\geq1\), after choosing \(c_*\leq\varepsilon\), we have $\sigma_*=c_*\nu^{1/2}
	\leq
	\varepsilon(\nu\alpha)^{1/2}$. Hence \eqref{eq:packet-full-L2} remains valid with the weaker weight \(\ee^{\sigma_*t}\).

It remains to recover the \(L_t^\infty L_y^2\) component.  Testing the exponentially conjugated homogeneous equation by \(\overline\omega/U''\), taking the real part, and using the uniform bounds \(0<c\leq U''\leq C\), we obtain
\begin{equation}\label{eq:packet-Linfty-energy}
	\|\ee^{\sigma_*t}\omega\|_{L_t^\infty L_y^2}^2
	+c\nu
	\|\ee^{\sigma_*t}\partial_y\omega\|_{L_t^2L_y^2}^2
	\lesssim
	\|w^{\rm in}\|_{L_y^2}^2
	+
	(\nu+\sigma_*)
	\|\ee^{\sigma_*t}\omega\|_{L_t^2L_y^2}^2.
\end{equation}
Noting
\[
	(\nu+\sigma_*)(\nu\alpha)^{-1/2}
	\lesssim
	\nu^{1/2}\alpha^{-1/2}
	+c_*\alpha^{-1/2}
	\lesssim1,
\]
we infer from \eqref{eq:packet-full-L2} and \eqref{eq:packet-Linfty-energy} that
\[
	\|\ee^{\sigma_*t}\omega\|_{L_t^\infty L_y^2}
	\lesssim
	\|w^{\rm in}\|_{H_\alpha^4}.
\]
By \eqref{eq:packet-full-L2} and $\alpha\leq K_0\nu^{-1/3}$, we get
\[
	\|\ee^{\sigma_*t}\omega\|_{L_t^2L_y^2}
	\lesssim
	(\nu\alpha)^{-1/4}
	\|w^{\rm in}\|_{H_\alpha^4} \lesssim (\nu^{\frac12} \alpha)^{-1}\|w^{\rm in}\|_{H_\alpha^4}.
\]
Together with \eqref{eq:packet-full-L2}, this proves all four components of the desired homogeneous estimate in the range $1\leq\alpha\leq K_0\nu^{-1/3}$.

\medskip
\noindent\underline{\bf Case II: $\alpha > K_0\nu^{-1/3}$.} If \(\alpha>K_0\nu^{-1/3}\), we use a direct energy argument.  Letting $\widetilde\omega=e^{\sigma_*t}\omega$, taking the \(L^2\)-inner product with \(\widetilde\omega\) and taking the real part, we get
\[
    \frac12\frac{d}{dt}\|\widetilde\omega\|_{L_y^2}^2
	+\nu\|\partial_y\widetilde\omega\|_{L_y^2}^2
	+\nu\alpha^2\|\widetilde\omega\|_{L_y^2}^2
	\leq
	C\alpha\|\widetilde\phi\|_{L_y^2}\|\widetilde\omega\|_{L_y^2}
	+\sigma_*\|\widetilde\omega\|_{L_y^2}^2.
\]
Since $\|\widetilde\phi\|_{L_y^2}\leq\alpha^{-2}\|\widetilde\omega\|_{L_y^2}$, the Orr--Sommerfeld coupling is bounded by $C\alpha^{-1}\|\widetilde\omega\|_{L_y^2}^2$. Moreover, \(\alpha>K_0\nu^{-1/3}\) implies $\alpha^{-1}
	\leq
	K_0^{-3}\nu\alpha^2$, while $\sigma_*=c_*\nu^{1/2}
	\leq
	c_*K_0^{-2}\nu\alpha^2$. Hence, choosing \(K_0\) sufficiently large and \(c_*>0\) sufficiently small, both terms are absorbed by the viscous dissipation.  Therefore
\[
	\|\ee^{\sigma_*t}\omega\|_{L_t^\infty L_y^2}^2
	+\nu\|\ee^{\sigma_*t}\partial_y\omega\|_{L_t^2L_y^2}^2
	+\nu\alpha^2
	\|\ee^{\sigma_*t}\omega\|_{L_t^2L_y^2}^2
	\lesssim
	\|w^{\rm in}\|_{L_y^2}^2.
\]
Since $\|u\|_{L_y^2}\leq\alpha^{-1}\|\omega\|_{L_y^2}$ and \(\alpha\geq K_0\nu^{-1/3}\), this estimate also yields
\[
	(\nu\alpha)^{1/4}
	\|\ee^{\sigma_*t}\omega\|_{L_t^2L_y^2}
	+
	\nu^{1/2}\alpha
	\|\ee^{\sigma_*t}\omega\|_{L_t^2L_y^2}
	+
	\alpha^{1/2}
	\|\ee^{\sigma_*t}u\|_{L_t^2L_y^2}
	\lesssim
	\|w^{\rm in}\|_{L_y^2}.
\]
Thus all components of the homogeneous estimate follow in the high-frequency regime. Combining the two cases, we complete the proog.
\end{proof}

\begin{Prop}\label{prop:frozen}
There exist $\delta_*,\nu_0,c_*,C>0$ such that, for $W\in\mathcal S_{\delta_*}$, $0<\nu\leq\nu_0$, $k\neq0$, and every solution of \eqref{eq:frozen-equation} on $I=[s,T]$ with $w(s)\in\mathcal D_k^4$,
\begin{align}
 \mathfrak E_k(I;w)
 \leq{}&C\norm{w(s)}_{H_k^4}
 +Ca_k\norm{\ee^{\sigma_*(t-s)}F^1}_{L_t^2(I;L_y^2)}
 \notag\\
 &+C\nu^{-1/2}\norm{\ee^{\sigma_*(t-s)}F^2}_{L_t^2(I;L_y^2)}.
\label{eq:uniform-frozen}
\end{align}
\end{Prop}

\begin{proof}
By Proposition \ref{prop:homogeneous-navier}, it suffices to consider zero initial data.  Extend the forcing by zero, conjugate by $\ee^{\sigma_*(t-s)}$, and Fourier transform in time.  The resulting scalar shift is admissible in Proposition~3.18 because $|k|\geq1$ and $c_*$ is fixed sufficiently small.  Proposition~3.18 of \cite{CLSZ2025}, used once with the $L^2$ norm and once with the Fourier-adapted $H^{-1}$ norm \eqref{eq:Hminus-k}, gives
\begin{align}
 &(\nu|k|)^{1/4}\norm{\ee^{\sigma_*(t-s)}w}_{L_t^2L_y^2}
 +|k|^{1/2}\norm{\ee^{\sigma_*(t-s)}u_k}_{L_t^2L_y^2}
 \notag\\
 &\qquad\lesssim
 a_k\norm{\ee^{\sigma_*(t-s)}F^1}_{L_t^2L_y^2}
 +\nu^{-1/2}\norm{\ee^{\sigma_*(t-s)}F^2}_{L_t^2L_y^2}.
\label{eq:frozen-two-components}
\end{align}
The $H^{-1}$ estimate gives the $\nu^{1/2}|k|L_t^2L_y^2$ component for $|k|\leq K_0\nu^{-1/3}$; for $|k|\geq K_0\nu^{-1/3}$ it follows from the direct weighted energy estimate.  In particular,
\begin{align}
 \norm{\ee^{\sigma_*(t-s)}w}_{L_t^2L_y^2}
 &\lesssim b_k\left(
 a_k\norm{\ee^{\sigma_*(t-s)}F^1}_{L_t^2L_y^2}
 +\nu^{-1/2}\norm{\ee^{\sigma_*(t-s)}F^2}_{L_t^2L_y^2}
 \right).
\label{eq:forced-bk-bound}
\end{align}
Finally, testing the weighted equation by $\overline w/(-W'')$, integrating by parts in the $F^2$ term, and using \eqref{eq:ab-extra} gives
\[
 \norm{\ee^{\sigma_*(t-s)}w}_{L_t^\infty L_y^2}
 \lesssim
 a_k\norm{\ee^{\sigma_*(t-s)}F^1}_{L_t^2L_y^2}
 +\nu^{-1/2}\norm{\ee^{\sigma_*(t-s)}F^2}_{L_t^2L_y^2}.
\]
Adding the homogeneous solution proves \eqref{eq:uniform-frozen}.
\end{proof}

\subsection{The slowly varying shear}

Note that
\begin{equation}\label{eq:frozen-consequences}
 \norm{\ee^{\sigma_*(t-s)}w}_{L_t^2(I;L_y^2)}\leq b_k\mathfrak E_k(I;w),
 \qquad
 \norm{\ee^{\sigma_*(t-s)}u_k}_{L_t^2(I;L_y^2)}
 \leq |k|^{-1/2}\mathfrak E_k(I;w),
\end{equation}
and
\begin{equation}\label{eq:phi-elliptic}
	\|\psi\|_{L_y^2}
	\leq
	|k|^{-2}\|w\|_{L_y^2},
	\qquad
	\|\partial_y\psi\|_{L_y^2}
	+
	|k|\|\psi\|_{L_y^2}
	\lesssim
	|k|^{-1}\|w\|_{L_y^2}.
\end{equation}
\begin{Lem}[Slow variation of the mean shear]\label{lem:heat-variation}
Let $m\geq6$.  Then
\begin{align}
 \sup_{t\geq0}\norm{A(t)}_{H_y^m}
 &\leq C(m)\norm{u_0^{1,\rm in}}_{H_y^m},
\label{eq:heat-uniform}\\
 \norm{A(t)-A(s)}_{W_y^{2,\infty}}
 &\leq C(m)\min\{\nu|t-s|,1\}\norm{u_0^{1,\rm in}}_{H_y^m}.
\label{eq:heat-difference}
\end{align}
Parity and the Neumann compatibility conditions are preserved.  Moreover, for the $\delta_*$ fixed in Proposition \ref{prop:frozen}, there exists $\delta_{\rm pr}>0$ such that
\begin{equation}\label{eq:profile-persistence}
 \norm{u_0^{1,\rm in}}_{H_y^m}\leq\delta_{\rm pr}
 \quad\Longrightarrow\quad
 V(t,\cdot)\in\mathcal S_{\delta_*}\quad\text{for every }t\geq0.
\end{equation}
\end{Lem}

\begin{proof}
The Neumann heat semigroup is bounded on $H^m$.  If $\nu|t-s|\leq1$, then
\[
 A(t)-A(s)=\nu\int_s^t\partial_y^2A(\tau)\,\mathrm d\tau,
\]
and $H^m(-1,1)\hookrightarrow W^{4,\infty}(-1,1)$ for $m\geq6$ gives \eqref{eq:heat-difference}; the case $\nu|t-s|>1$ follows from \eqref{eq:heat-uniform}.  The remaining assertions follow from the symmetry of the Neumann semigroup and the smallness of $A$ in $H^m$.
\end{proof}

Consider
\begin{equation}\label{eq:nonautonomous-linear}
\left\{
\begin{aligned}
 &\partial_tw-\nu\Delta_kw+ikV(t,y)w-ikV''(t,y)\psi
       =-ikF^1-\partial_yF^2,\\
 &\Delta_k\psi=w,\qquad \psi(t,\pm1)=w(t,\pm1)=0,\qquad w(0)=w^{\rm in}.
\end{aligned}
\right.
\end{equation}

\begin{Thm}[Nonautonomous linear estimate]\label{thm:nonautonomous}
There exist $\delta_0,\nu_0,c,C>0$ such that, if
\begin{equation}\label{eq:adiabatic-condition}
 \norm{u_0^{1,\rm in}}_{H_y^m}\leq\delta_0\nu^{1/6},
\end{equation}
then, for every $T>0$, $0<\nu<\nu_0$, $k\neq0$, and $w^{\rm in}\in\mathcal D_k^4$,
\begin{align}
 &\norm{\ee^{c\nu^{1/2}t}w}_{L_t^\infty(0,T;L_y^2)}
 +(\nu|k|)^{1/4}\norm{\ee^{c\nu^{1/2}t}w}_{L_t^2(0,T;L_y^2)}
 +\nu^{1/2}|k|\norm{\ee^{c\nu^{1/2}t}w}_{L_t^2(0,T;L_y^2)}
 \notag\\
 &\quad
 +|k|^{1/2}\norm{\ee^{c\nu^{1/2}t}u_k}_{L_t^2(0,T;L_y^2)}
 \notag\\
 &\leq C\norm{w^{\rm in}}_{H_k^4}
 +Ca_k\norm{\ee^{c\nu^{1/2}t}F^1}_{L_t^2(0,T;L_y^2)}
 +C\nu^{-1/2}\norm{\ee^{c\nu^{1/2}t}F^2}_{L_t^2(0,T;L_y^2)}.
\label{eq:nonautonomous-estimate}
\end{align}
The constants are independent of $T$, $k$, and $\nu$.
\end{Thm}

\begin{proof}
Let
\[
	\tau_\nu=L\nu^{-1/2},
	\quad
	t_j=j\tau_\nu,
	\quad
	I_j=[t_j,t_{j+1}),
	\quad
	V_j=V(t_j),
\]
where \(L\geq1\) is a fixed sufficiently large constant.  Since the background shear \(V(t,y)\) varies slowly in time, we freeze it on each interval \(I_j\) at its left endpoint \(t_j\).  Thus, on \(I_j\), the frozen operator is $\mathcal L_j:=\mathcal L_{V_j,k}$, that is,
\[
	\mathcal L_j z
	=
	-\nu\Delta_k z
	+ikV_jz
	-ikV_j''\psi_z,
	\qquad
	\Delta_k\psi_z=z,
	\qquad
	\psi_z(\pm1)=0.
\]
The true operator on the same interval is
\[
	\mathcal L_{V(t),k}z
	=
	-\nu\Delta_k z
	+ikV(t)z
	-ikV''(t)\psi_z.
\]
Therefore,
\[
	(\mathcal L_{V(t),k}-\mathcal L_j)z
	=
	ik\left[
	(V(t)-V_j)z
	-
	(V''(t)-V_j'')\psi_z
	\right].
\]
For convenience, we denote the quantity in brackets by
\begin{equation*}
	Q_j[z]
	:=
	(V-V_j)z
	-
	(V''-V_j'')\psi_z.
\end{equation*}
Hence, $(\mathcal L_{V(t),k}-\mathcal L_j)z
	=
	ikQ_j[z]$. Thus \(Q_j[z]\) measures precisely the error caused by replacing the time-dependent shear \(V(t)\) by the frozen shear \(V_j\) on the interval \(I_j\). By \eqref{eq:frozen-consequences}, \eqref{eq:phi-elliptic}, and \eqref{eq:heat-difference},
\begin{equation}\label{eq:Dj-basic}
 a_k\norm{Q_j[z]}_{L_t^2(I_j;L_y^2)}
 \leq Ca_kb_k\norm{V-V_j}_{L_t^\infty(I_j;W_y^{2,\infty})}\mathfrak E_k([t_j,\infty);z)
 \leq CL\nu^{-1/6}\norm{u_0^{1,\rm in}}_{H^m}\mathfrak E_k([t_j,\infty);z).
\end{equation}

Extend \(F^1\) and \(F^2\) by zero for \(t>T\).  We construct the solution block by block. The idea is to introduce, on each block \(I_j\), a new layer \(w^{[j]}\) which corrects the error produced by freezing the time-dependent operator at \(V_j\).

\medskip
\noindent\underline{The first block \(I_0=[0,t_1)\).}
We first define \(w^{[0]}\) by
\begin{equation}\label{eq:layer0-equation}
\left\{
\begin{aligned}
	&(\partial_t+\mathcal L_0)w^{[0]}
	=
	-ik\bigl(F^1+Q_0[w^{[0]}]\bigr)-\partial_yF^2,
	\qquad t\in I_0,\\
	&w^{[0]}(0)=w^{\rm in}.
\end{aligned}
\right.
\end{equation}
Since
\[
	\mathcal L_{V(t),k}w^{[0]}
	=
	\mathcal L_0w^{[0]}
	+ikQ_0[w^{[0]}],
\]
equation \eqref{eq:layer0-equation} is exactly equivalent on \(I_0\) to
\[
	(\partial_t+\mathcal L_{V(t),k})w^{[0]}
	=
	-ikF^1-\partial_yF^2.
\]
Thus, on the first block, \(w^{[0]}\) already coincides with the solution of the original nonautonomous equation. After the first block, we keep the same layer and let it evolve according to its frozen homogeneous equation:
\begin{equation}\label{eq:layer0-tail}
	(\partial_t+\mathcal L_0)w^{[0]}=0,
	\qquad t\geq t_1,
\end{equation}
with initial value \(w^{[0]}(t_1)\).  Hence \(w^{[0]}\) is defined on the whole half-line \([0,\infty)\).

\medskip
\noindent\underline{The second block \(I_1=[t_1,t_2)\).}
On \(I_1\), by \eqref{eq:layer0-tail}, we have
\begin{equation}\label{eq:layer0-defect-I1}
	(\partial_t+\mathcal L_{V(t),k})w^{[0]}
	=
	ikQ_0[w^{[0]}].
\end{equation}
We then introduce a new layer \(w^{[1]}\), born at \(t=t_1\), with zero initial data:
\begin{equation}\label{eq:layer1-equation}
\left\{
\begin{aligned}
	&(\partial_t+\mathcal L_1)w^{[1]}
	=
	-ik\bigl(
	F^1+Q_0[w^{[0]}]+Q_1[w^{[1]}]
	\bigr)
	-\partial_yF^2,
	\qquad t\in I_1,\\
	&w^{[1]}(t_1)=0.
\end{aligned}
\right.
\end{equation}
Using
\[
	\mathcal L_{V(t),k}w^{[1]}
	=
	\mathcal L_1w^{[1]}
	+ikQ_1[w^{[1]}],
\]
we obtain
\[
	(\partial_t+\mathcal L_{V(t),k})w^{[1]}
	=
	-ikF^1-\partial_yF^2
	-ikQ_0[w^{[0]}].
\]
Adding this identity to \eqref{eq:layer0-defect-I1} gives
\[
	(\partial_t+\mathcal L_{V(t),k})
	\bigl(w^{[0]}+w^{[1]}\bigr)
	=
	-ikF^1-\partial_yF^2
	\qquad\text{on }I_1.
\]
Thus $w=w^{[0]}+w^{[1]}$ on $I_1$. For \(t\geq t_2\), the second layer is continued by the frozen homogeneous evolution
\[
	(\partial_t+\mathcal L_1)w^{[1]}=0.
\]

\medskip
\noindent\underline{The third block \(I_2=[t_2,t_3)\).}
On \(I_2\), both old layers are homogeneous with respect to their own frozen operators:
\[
	(\partial_t+\mathcal L_0)w^{[0]}=0,
	\qquad
	(\partial_t+\mathcal L_1)w^{[1]}=0.
\]
Consequently,
\[
	(\partial_t+\mathcal L_{V(t),k})w^{[0]}
	=
	ikQ_0[w^{[0]}],
\]
and
\[
	(\partial_t+\mathcal L_{V(t),k})w^{[1]}
	=
	ikQ_1[w^{[1]}].
\]
We therefore introduce \(w^{[2]}\), with \(w^{[2]}(t_2)=0\), satisfying
\begin{equation}\label{eq:layer2-equation}
	(\partial_t+\mathcal L_2)w^{[2]}
	=
	-ik\bigl(
	F^1
	+Q_0[w^{[0]}]
	+Q_1[w^{[1]}]
	+Q_2[w^{[2]}]
	\bigr)
	-\partial_yF^2
\end{equation}
on \(I_2\).  Passing from \(\mathcal L_2\) to the true operator cancels the self-term \(Q_2[w^{[2]}]\), and hence
\[
	(\partial_t+\mathcal L_{V(t),k})w^{[2]}
	=
	-ikF^1-\partial_yF^2
	-ikQ_0[w^{[0]}]
	-ikQ_1[w^{[1]}].
\]
Adding the equations for the three layers gives
\[
	(\partial_t+\mathcal L_{V(t),k})
	\bigl(
	w^{[0]}+w^{[1]}+w^{[2]}
	\bigr)
	=
	-ikF^1-\partial_yF^2
	\qquad\text{on }I_2.
\]

\medskip
\noindent\underline{The general block \(I_j\).}
Proceeding inductively, suppose that \(w^{[0]},\ldots,w^{[j-1]}\) have already been constructed.  Each old layer \(w^{[r]}\), \(r<j\), is homogeneous with respect to the operator at its birth time:
\begin{equation}\label{eq:old-layer-homogeneous}
	(\partial_t+\mathcal L_r)w^{[r]}=0,
	\qquad t\geq t_{r+1}.
\end{equation}
Therefore, on \(I_j\),
\begin{equation}\label{eq:old-layer-defect}
	(\partial_t+\mathcal L_{V(t),k})w^{[r]}
	=
	ikQ_r[w^{[r]}],
	\qquad
	0\leq r<j.
\end{equation}

We now define \(w^{[j]}\) by
\begin{equation}\label{eq:layerj-equation}
\left\{
\begin{aligned}
	&(\partial_t+\mathcal L_j)w^{[j]}
	=
	-ik\left(
	F^1
	+\sum_{r=0}^{j-1}Q_r[w^{[r]}]
	+Q_j[w^{[j]}]
	\right)
	-\partial_yF^2,
	\qquad t\in I_j,\\
	&w^{[j]}(t_j)=0.
\end{aligned}
\right.
\end{equation}
For \(t\geq t_{j+1}\), the forcing of this layer is switched off and \(w^{[j]}\) is continued by
\begin{equation}\label{eq:layerj-tail}
	(\partial_t+\mathcal L_j)w^{[j]}=0.
\end{equation}
Thus every layer is defined on the whole half-line \([t_j,\infty)\): it is forced only on its birth block and evolves homogeneously afterwards.

On \(I_j\), using
\[
	\mathcal L_{V(t),k}w^{[j]}
	=
	\mathcal L_jw^{[j]}
	+ikQ_j[w^{[j]}],
\]
equation \eqref{eq:layerj-equation} becomes
\begin{equation}\label{eq:new-layer-true-operator}
	(\partial_t+\mathcal L_{V(t),k})w^{[j]}
	=
	-ikF^1-\partial_yF^2
	-ik\sum_{r=0}^{j-1}Q_r[w^{[r]}].
\end{equation}
On the other hand, summing \eqref{eq:old-layer-defect} over \(0\leq r<j\) gives
\[
	(\partial_t+\mathcal L_{V(t),k})
	\sum_{r=0}^{j-1}w^{[r]}
	=
	ik\sum_{r=0}^{j-1}Q_r[w^{[r]}].
\]
Adding this identity to \eqref{eq:new-layer-true-operator}, all frozen-profile defects cancel exactly:
\begin{equation}\label{eq:layer-sum-equation}
	(\partial_t+\mathcal L_{V(t),k})
	\sum_{r=0}^{j}w^{[r]}
	=
	-ikF^1-\partial_yF^2
	\qquad\text{on }I_j.
\end{equation}
Therefore
\begin{equation}\label{eq:layer-sum}
	w(t)=\sum_{r=0}^{j}w^{[r]}(t),
	\qquad
	t\in I_j,
\end{equation}
solves the original nonautonomous equation on \(I_j\).  Since \(w^{[j]}(t_j)=0\) for every \(j\geq1\), these representations agree at the block interfaces \(t=t_j\), and hence define one continuous solution on \([0,\infty)\).  By uniqueness, this solution is precisely the solution of \eqref{eq:nonautonomous-linear}.

Choose $0<c<\frac{c_*}{4}$, and define
\begin{equation}\label{eq:Mj}
	M_j
	:=
	\ee^{c\nu^{1/2}t_j}
	\mathfrak E_k([t_j,\infty);w^{[j]}),
\end{equation}
where, in the definition of \(\mathfrak E_k([t_j,\infty);w^{[j]})\), the exponential weight is
\[
	\ee^{\sigma_*(t-t_j)},
	\qquad
	\sigma_*=c_*\nu^{1/2}.
\]
We now apply Proposition \ref{prop:frozen} to the equation for \(w^{[j]}\) on its birth block \(I_j\).  Recall that
\[
	(\partial_t+\mathcal L_j)w^{[j]}
	=
	-ik\left(
	F^1+\sum_{r=0}^{j-1}Q_r[w^{[r]}]+Q_j[w^{[j]}]
	\right)
	-\partial_yF^2
\]
on \(I_j\), with \(w^{[j]}(t_j)=0\) for \(j\geq1\), while \(w^{[0]}(0)=w^{\rm in}\).  Since the forcing is switched off after \(t_{j+1}\), Proposition \ref{prop:frozen} gives
\begin{align}
	\mathfrak E_k([t_j,\infty);w^{[j]})
	\leq{}&
	C\mathbf 1_{\{j=0\}}\|w^{\rm in}\|_{H_k^4}
	+
	Ca_k
	\left\|
	\ee^{\sigma_*(t-t_j)}F^1
	\right\|_{L_t^2(I_j;L_y^2)}
	\notag\\
	&+
	C\nu^{-1/2}
	\left\|
	\ee^{\sigma_*(t-t_j)}F^2
	\right\|_{L_t^2(I_j;L_y^2)}
	+
	Ca_k
	\left\|
	\ee^{\sigma_*(t-t_j)}Q_j[w^{[j]}]
	\right\|_{L_t^2(I_j;L_y^2)}
	\notag\\
	&+
	Ca_k
	\sum_{r=0}^{j-1}
	\left\|
	\ee^{\sigma_*(t-t_j)}Q_r[w^{[r]}]
	\right\|_{L_t^2(I_j;L_y^2)}.
\label{eq:Mj-first}
\end{align}

Multiplying \eqref{eq:Mj-first} by \(\ee^{c\nu^{1/2}t_j}\), we compare the relative frozen weight with the global weight.  For \(t\in I_j\), we have
\[
	0\leq t-t_j\leq L\nu^{-1/2},
\]
and hence
\[
	\ee^{c\nu^{1/2}t_j}
	\ee^{\sigma_*(t-t_j)}
	=
	\ee^{c\nu^{1/2}t}
	\ee^{(\sigma_*-c\nu^{1/2})(t-t_j)}
	\leq
	\ee^{(c_*-c)L}
	\ee^{c\nu^{1/2}t}.
\]
Since \(L\) is fixed, the factor \(\ee^{(c_*-c)L}\) is harmless.  Therefore the first three terms on the right-hand side of \eqref{eq:Mj-first} satisfy
\begin{align}
	M_j
	\leq{}&
	C\mathbf 1_{\{j=0\}}\|w^{\rm in}\|_{H_k^4}
	+
	Ca_k
	\left\|
	\ee^{c\nu^{1/2}t}F^1
	\right\|_{L_t^2(I_j;L_y^2)}
	\notag\\
	&+
	C\nu^{-1/2}
	\left\|
	\ee^{c\nu^{1/2}t}F^2
	\right\|_{L_t^2(I_j;L_y^2)}
	+
	Ca_k\ee^{c\nu^{1/2}t_j}
	\left\|
	\ee^{\sigma_*(t-t_j)}
	Q_j[w^{[j]}]
	\right\|_{L_t^2(I_j;L_y^2)}
	\notag\\
	&+
	Ca_k\ee^{c\nu^{1/2}t_j}
	\sum_{r=0}^{j-1}
	\left\|
	\ee^{\sigma_*(t-t_j)}
	Q_r[w^{[r]}]
	\right\|_{L_t^2(I_j;L_y^2)}.
\label{eq:Mj-second}
\end{align}

We estimate the last two terms separately. For \(t\in I_j\), using
\[
	\|Q_j[w^{[j]}]\|_{L_y^2}
	\lesssim
	\|V(t)-V_j\|_{W^{2,\infty}}
	\|w^{[j]}\|_{L_y^2},
\]
\[
	\left\|
	\ee^{\sigma_*(t-t_j)}w^{[j]}
	\right\|_{L_t^2(I_j;L_y^2)}
	\leq
	b_k
	\mathfrak E_k([t_j,\infty);w^{[j]}),
\]
and Lemma \ref{lem:heat-variation}, we obtain
\begin{equation}\label{eq:self-layer-detailed}
	\ee^{c\nu^{1/2}t_j}
	a_k
	\left\|
	\ee^{\sigma_*(t-t_j)}
	Q_j[w^{[j]}]
	\right\|_{L_t^2(I_j;L_y^2)}
	\lesssim
	L\nu^{-1/6}
	\|u_0^{1,\rm in}\|_{H^m}
	M_j \lesssim CL\delta_0 M_j.
\end{equation}
After choosing \(\delta_0>0\) sufficiently small, depending on the fixed \(L\), this term can be absorbed into the left-hand side. For the last term, fix \(r<j\). For \(t\in I_j\), we have
\[
	\ee^{\sigma_*(t-t_j)}
	=
	\ee^{-\sigma_*(t_j-t_r)}
	\ee^{\sigma_*(t-t_r)},
\]
and hence
\begin{align}
	\left\|
	\ee^{\sigma_*(t-t_j)}
	w^{[r]}
	\right\|_{L_t^2(I_j;L_y^2)}
	&\leq
	\ee^{-\sigma_*(t_j-t_r)}
	\left\|
	\ee^{\sigma_*(t-t_r)}
	w^{[r]}
	\right\|_{L_t^2(I_j;L_y^2)}
	\notag\\
	&\leq
	b_k
	\ee^{-\sigma_*(t_j-t_r)}
	\mathfrak E_k([t_r,\infty);w^{[r]}).
\label{eq:old-layer-weight}
\end{align}
Next, using
\[
	0\leq t-t_r
	\leq
	(j-r+1)L\nu^{-1/2}
\]
and Lemma \ref{lem:heat-variation}, we have
\begin{equation}\label{eq:old-profile-difference}
	\|V(t)-V_r\|_{W^{2,\infty}}
	\lesssim
	\|u_0^{1,\rm in}\|_{H^m}
	\min\left\{
	L(j-r+1)\nu^{1/2},
	1
	\right\}.
\end{equation}
Using again the elliptic estimate for \(\psi^{[r]}\), we have
\[
	\|Q_r[w^{[r]}]\|_{L_y^2}
	\lesssim
	\|V(t)-V_r\|_{W^{2,\infty}}
	\|w^{[r]}\|_{L_y^2}.
\]
Combining this with \eqref{eq:old-layer-weight} and \eqref{eq:old-profile-difference}, we obtain
\begin{align}
	\ee^{c\nu^{1/2}t_j}
	a_k
	\left\|
	\ee^{\sigma_*(t-t_j)}
	Q_r[w^{[r]}]
	\right\|_{L_t^2(I_j;L_y^2)}
	&\lesssim
	a_kb_k
	\|u_0^{1,\rm in}\|_{H^m}
	\min\left\{
	L(j-r+1)\nu^{1/2},
	1
	\right\}
	\notag\\
	&\qquad\times
	\ee^{c\nu^{1/2}t_j}
	\ee^{-\sigma_*(t_j-t_r)}
	\mathfrak E_k([t_r,\infty);w^{[r]}).
\label{eq:old-layer-before-weight}
\end{align}
By the definition of \(M_r\),
\[
	\mathfrak E_k([t_r,\infty);w^{[r]})
	=
	\ee^{-c\nu^{1/2}t_r}M_r.
\]
Denote $q:=\ee^{-(c_*-c)L}\in(0,1)$. Hence the exponential factor in \eqref{eq:old-layer-before-weight} becomes
\begin{align*}
	\ee^{c\nu^{1/2}t_j}
	\ee^{-\sigma_*(t_j-t_r)}
	\ee^{-c\nu^{1/2}t_r} =
	\exp\left(
	-(c_*-c)\nu^{1/2}(t_j-t_r)
	\right)=
	q^{j-r}.
\end{align*}
Using \(a_kb_k\lesssim\nu^{-2/3}\), we obtain
\begin{equation}\label{eq:old-layer-final}
	\ee^{c\nu^{1/2}t_j}
	a_k
	\left\|
	\ee^{\sigma_*(t-t_j)}
	Q_r[w^{[r]}]
	\right\|_{L_t^2(I_j;L_y^2)}
	\lesssim
	L\nu^{-1/6}
	\|u_0^{1,\rm in}\|_{H^m}
	(j-r+1)q^{j-r}M_r.
\end{equation}

Substituting the self estimate \eqref{eq:self-layer-detailed} and the old-layer estimate \eqref{eq:old-layer-final} into \eqref{eq:Mj-second}, and absorbing the self term, we obtain
\begin{align}
	M_j\leq{}&
	Ca_k
	\left\|
	\ee^{c\nu^{1/2}t}F^1
	\right\|_{L_t^2(I_j;L_y^2)}
	+
	C\nu^{-1/2}
	\left\|
	\ee^{c\nu^{1/2}t}F^2
	\right\|_{L_t^2(I_j;L_y^2)}
	\notag\\
	&+
	C\mathbf 1_{\{j=0\}}
	\|w^{\rm in}\|_{H_k^4}
	\notag\\
	&+
	CL\nu^{-1/6}
	\|u_0^{1,\rm in}\|_{H^m}
	\sum_{r=0}^{j-1}
	(j-r+1)q^{j-r}M_r.
\label{eq:Mj-recurrence}
\end{align}

By Minkowski's inequality, we have
\begin{align*}
	\left[
	\sum_{j=0}^{\infty}
	\left(
	\sum_{r=0}^{j-1}(j-r+1)q^{j-r}M_r
	\right)^2
	\right]^{1/2}
	\leq
	\sum_{n=1}^{\infty}(n+1)q^n
	\left(
	\sum_{j=n}^{\infty}M_{j-n}^2
	\right)^{1/2}
	\leq
	\left(
	\sum_{n=1}^{\infty}(n+1)q^n
	\right)
	\left(
	\sum_{j=0}^{\infty}M_j^2
	\right)^{1/2}.
\end{align*}
Therefore, using \eqref{eq:adiabatic-condition} and choosing \(\delta_0>0\) sufficiently small, the last term in \eqref{eq:Mj-recurrence} can be absorbed, which gives
\begin{equation}\label{eq:M-square-final}
	\left(
	\sum_{j=0}^{\infty}M_j^2
	\right)^{1/2}
	\lesssim
	\|w^{\rm in}\|_{H_k^4}
	+
	a_k
	\left\|
	\ee^{c\nu^{1/2}t}F^1
	\right\|_{L_t^2(0,T;L_y^2)}
	+
	\nu^{-1/2}
	\left\|
	\ee^{c\nu^{1/2}t}F^2
	\right\|_{L_t^2(0,T;L_y^2)},
\end{equation}
where we used 
\[
	\sum_{j=0}^{\infty}
	\left\|
	\ee^{c\nu^{1/2}t}F^i
	\right\|_{L_t^2(I_j;L_y^2)}^2
	=
	\left\|
	\ee^{c\nu^{1/2}t}F^i
	\right\|_{L_t^2(0,T;L_y^2)}^2,
	\qquad i=1,2.
\]

We also need a uniform bound on each \(M_j\).  Taking the supremum in \eqref{eq:Mj-recurrence}, we have
\begin{align*}
	\sup_{j\geq0}M_j
	\leq{}&
	C\|w^{\rm in}\|_{H_k^4}
	+
	Ca_k
	\sup_{j\geq0}
	\left\|
	\ee^{c\nu^{1/2}t}F^1
	\right\|_{L_t^2(I_j;L_y^2)}
	\\
	&+
	C\nu^{-1/2}
	\sup_{j\geq0}
	\left\|
	\ee^{c\nu^{1/2}t}F^2
	\right\|_{L_t^2(I_j;L_y^2)}
	\\
	&+
	CL\nu^{-1/6}
	\|u_0^{1,\rm in}\|_{H^m}
	\left(
	\sum_{n=1}^{\infty}(n+1)q^n
	\right)
	\sup_{j\geq0}M_j.
\end{align*}
After decreasing \(\delta_0\) once more, the last term is absorbed and we obtain
\begin{equation}\label{eq:M-sup}
	\sup_{j\geq0}M_j
	\lesssim
	\|w^{\rm in}\|_{H_k^4}
	+
	a_k
	\left\|
	\ee^{c\nu^{1/2}t}F^1
	\right\|_{L_t^2(0,T;L_y^2)}
	+
	\nu^{-1/2}
	\left\|
	\ee^{c\nu^{1/2}t}F^2
	\right\|_{L_t^2(0,T;L_y^2)}.
\end{equation}

It remains to reconstruct the full solution.  For \(t\in I_j\), recall that
\[
	w(t)=\sum_{r=0}^{j}w^{[r]}(t).
\]
For \(0\leq r\leq j\), since
\[
	M_r
	=
	\ee^{c\nu^{1/2}t_r}
	\mathfrak E_k([t_r,\infty);w^{[r]}),
\]
we have, for \(t\in I_j\),
\[
	\ee^{c\nu^{1/2}t}
	=
	\ee^{c\nu^{1/2}t_r}
	\ee^{-(\sigma_*-c\nu^{1/2})(t-t_r)}
	\ee^{\sigma_*(t-t_r)} \lesssim q^{j-r} \ee^{c\nu^{1/2}t_r} \ee^{\sigma_*(t-t_r)}  .
\]
Therefore, directly from the definition of the frozen norm, we infer that
\begin{align*}
	&\|\ee^{c\nu^{1/2}t}w^{[r]}\|_{L_t^\infty(I_j;L_y^2)}
	+
	(\nu|k|)^{1/4}
	\|\ee^{c\nu^{1/2}t}w^{[r]}\|_{L_t^2(I_j;L_y^2)}
	\notag\\
	&\qquad
	+
	\nu^{1/2}|k|
	\|\ee^{c\nu^{1/2}t}w^{[r]}\|_{L_t^2(I_j;L_y^2)}
	+
	|k|^{1/2}
	\|\ee^{c\nu^{1/2}t}u_k^{[r]}\|_{L_t^2(I_j;L_y^2)}
	\lesssim
	q^{j-r}M_r.
\end{align*}
Summing over \(0\leq r\leq j\), we obtain on \(I_j\)
\begin{align*}
	&\|\ee^{c\nu^{1/2}t}w\|_{L_t^\infty(I_j;L_y^2)}
	+
	(\nu|k|)^{1/4}
	\|\ee^{c\nu^{1/2}t}w\|_{L_t^2(I_j;L_y^2)}
	\notag\\
	&\qquad
	+
	\nu^{1/2}|k|
	\|\ee^{c\nu^{1/2}t}w\|_{L_t^2(I_j;L_y^2)}
	+
	|k|^{1/2}
	\|\ee^{c\nu^{1/2}t}u_k\|_{L_t^2(I_j;L_y^2)}
	\lesssim
	\sum_{r=0}^{j}q^{j-r}M_r.
\end{align*}
For the \(L_t^2\)-terms, we have
\begin{align*}
	\left[
	\sum_{j=0}^{\infty}
	\left(
	\sum_{r=0}^{j}q^{j-r}M_r
	\right)^2
	\right]^{1/2}
	\leq
	\sum_{n=0}^{\infty}q^n
	\left(
	\sum_{r=0}^{\infty}M_r^2
	\right)^{1/2}
	=
	\frac{1}{1-q}
	\left(
	\sum_{r=0}^{\infty}M_r^2
	\right)^{1/2}.
\end{align*}
For the \(L_t^\infty L_y^2\)-term, we have
\[
	\sup_{j\geq0}
	\sum_{r=0}^{j}q^{j-r}M_r
	\leq
	\frac{1}{1-q}
	\sup_{r\geq0}M_r.
\]
Hence,
\begin{align*}
	&\|\ee^{c\nu^{1/2}t}w\|_{L_t^\infty(0,T;L_y^2)}
	+
	(\nu|k|)^{1/4}
	\|\ee^{c\nu^{1/2}t}w\|_{L_t^2(0,T;L_y^2)}
	\\
	&\quad
	+
	\nu^{1/2}|k|
	\|\ee^{c\nu^{1/2}t}w\|_{L_t^2(0,T;L_y^2)}
	+
	|k|^{1/2}
	\|\ee^{c\nu^{1/2}t}u_k\|_{L_t^2(0,T;L_y^2)}
	\\
	&\lesssim
	\sup_{r\geq0}M_r
	+
	\left(
	\sum_{r=0}^{\infty}M_r^2
	\right)^{1/2}.
\end{align*}
Combining this with \eqref{eq:M-square-final} and \eqref{eq:M-sup} proves \eqref{eq:nonautonomous-estimate}.
\end{proof}

\section{Finite-channel nonlinear closure}
\label{sec:channel-closure}

\begin{proof}[Proof of Theorem \ref{thm:channel-main}]

We first record the exact equation satisfied by the nonzero modes after the free mean has been incorporated into the principal shear.  Since $P_0u^2=0$, $P_0u^1=A+r$, and $P_0\omega=A'+\zeta$, the identities $ik u_k^1+\partial_yu_k^2=0$ and $u_k^2=-ik\psi_k$ show that the terms containing $A$ combine exactly with the original Poiseuille operator.  Consequently, for every $k\neq0$,
\begin{equation}\label{eq:exact-nonzero-equation}
\left\{
\begin{aligned}
 &\partial_t\omega_k-\nu\Delta_k\omega_k+ikV\omega_k-ikV''\psi_k\\
 &\qquad=-ik\bigl((u_{\neq}^1\omega_{\neq})_k+r\omega_k+u_k^1\zeta\bigr)
 -\partial_y\bigl((u_{\neq}^2\omega_{\neq})_k+u_k^2\zeta\bigr),\\
 &\Delta_k\psi_k=\omega_k,
 \quad \psi_k(t,\pm1)=\omega_k(t,\pm1)=0.
\end{aligned}
\right.
\end{equation}

Denote 
\begin{align*}
 &E_k(T):=\norm{\ee^{c\nu^{1/2}t}\omega_k}_{L_t^\infty(0,T;L_y^2)}
 +(\nu|k|)^{1/4}\norm{\ee^{c\nu^{1/2}t}\omega_k}_{L_t^2(0,T;L_y^2)}
 \\
 &\qquad+\nu^{1/2}|k|\norm{\ee^{c\nu^{1/2}t}\omega_k}_{L_t^2(0,T;L_y^2)}
 +|k|^{1/2}\norm{\ee^{c\nu^{1/2}t}u_k}_{L_t^2(0,T;L_y^2)}\\
&X(T)=\sum_{k\neq0}E_k(T),
 \qquad
 Z(T)=\norm{\zeta}_{L^\infty(0,T;L_y^2)}.
\end{align*}

\medskip
\noindent\underline{\bf Estimate of $X(T)$.} The one-dimensional Gagliardo--Nirenberg inequality and \eqref{eq:frozen-consequences} give
\begin{align}
 \norm{\ee^{c\nu^{1/2}t}u_k^1}_{L_t^2(0,T;L_y^\infty)}
 &\leq C\nu^{-1/8}E_k(T),
\label{eq:channel-u1}\\
 \norm{\ee^{c\nu^{1/2}t}u_k^2}_{L_t^2(0,T;L_y^\infty)}
 &\leq CE_k(T).
\label{eq:channel-u2}
\end{align}
Indeed, using
\begin{align*}
 \norm{u_k^j}_{L_t^2L_y^2}&\leq |k|^{-1/2}E_k,
 \qquad j=1,2,\\
 \norm{\partial_yu_k^2}_{L_t^2L_y^2}&\leq |k|^{1/2}E_k,\\
 \norm{\partial_yu_k^1}_{L_t^2L_y^2}
 &\leq\norm{\omega_k}_{L_t^2L_y^2}
       +|k|\norm{u_k^2}_{L_t^2L_y^2}
 \leq (b_k+|k|^{1/2})E_k.
\end{align*}
and
\[
 \norm{f}_{L_y^\infty}^2
 \leq C\norm{f}_{L_y^2}
 \bigl(\norm{\partial_y f}_{L_y^2}+\norm{f}_{L_y^2}\bigr),
\]
we have
\begin{align*}
 \norm{u_k^1}_{L_t^2L_y^\infty}^2
 &\leq C\bigl(|k|^{-1/2}b_k+1+|k|^{-1}\bigr)E_k^2
 \leq C\nu^{-1/4}E_k^2,\\
 \norm{u_k^2}_{L_t^2L_y^\infty}^2
 &\leq C|k|^{-1/2}\bigl(|k|^{1/2}+|k|^{-1/2}\bigr)E_k^2
 \leq CE_k^2,
\end{align*}
which give \eqref{eq:channel-u1}--\eqref{eq:channel-u2}.

Note that
\[
 \sum_{k\neq0}a_k\norm{(u_{\neq}^1\omega_{\neq})_k}_{L_t^2L_y^2}
 \leq (\sup_{k\neq0}a_k)
 \sum_{\ell,j\neq0}\norm{u_\ell^1}_{L_t^2L_y^\infty}
 \norm{\omega_j}_{L_t^\infty L_y^2}
 \leq C\nu^{-5/8}X(T)^2.
\]
Then, by \eqref{eq:channel-u1}--\eqref{eq:channel-u2}, we have
\begin{align}
 \sum_{k\neq0}a_k
 \norm{\ee^{c\nu^{1/2}t}(u_{\neq}^1\omega_{\neq})_k}_{L_t^2L_y^2}
 \leq C\nu^{-5/8}X(T)^2,
\label{eq:NN-horizontal}
\end{align}
Similarly,
\begin{align}
     \sum_{k\neq0}\nu^{-1/2}
 \norm{\ee^{c\nu^{1/2}t}(u_{\neq}^2\omega_{\neq})_k}_{L_t^2L_y^2}
 \leq C\nu^{-1/2}X(T)^2.\label{eq:NN-vertical}
\end{align}

We next estimate the residual mean interactions.  The mean velocity equation gives
\begin{equation}\label{eq:r-equation}
 \partial_tr-\nu\partial_y^2r
 =-\partial_y (u_{\neq}^2u_{\neq}^1)_0,
 \qquad \partial_yr(t,\pm1)=0,
 \qquad r(0)=0.
\end{equation}
Due to $u_{\neq}^2(t,x,\pm1)=0$, integration of \eqref{eq:r-equation} in $y$ shows that $\int_{-1}^1r(t,y)\,\,\mathrm{d} y=0$ for all $t$.  Therefore
\begin{equation}\label{eq:r-poincare}
 \norm{r(t)}_{L_y^\infty}\leq C\norm{\partial_yr(t)}_{L_y^2}=C\norm{\zeta(t)}_{L_y^2}.
\end{equation}
Using \eqref{eq:ab-critical}, \eqref{eq:channel-u1}, \eqref{eq:channel-u2}, and \eqref{eq:r-poincare}, the three residual mean fluxes in \eqref{eq:exact-nonzero-equation} satisfy
\begin{align}
 \sum_{k\neq0}a_k
 \norm{\ee^{c\nu^{1/2}t}r\omega_k}_{L_t^2L_y^2}
 &\leq C\nu^{-2/3}Z(T)X(T),
\label{eq:mean-rw}\\
 \sum_{k\neq0}a_k
 \norm{\ee^{c\nu^{1/2}t}u_k^1\zeta}_{L_t^2L_y^2}
 &\leq C\nu^{-5/8}Z(T)X(T),
\label{eq:mean-u1zeta}\\
 \sum_{k\neq0}\nu^{-1/2}
 \norm{\ee^{c\nu^{1/2}t}u_k^2\zeta}_{L_t^2L_y^2}
 &\leq C\nu^{-1/2}Z(T)X(T).
\label{eq:mean-u2zeta}
\end{align}
Applying Theorem \ref{thm:nonautonomous} to \eqref{eq:exact-nonzero-equation}, summing over $k\neq0$, and using \eqref{eq:NN-horizontal}--\eqref{eq:mean-u2zeta}, we obtain
\begin{equation}\label{eq:channel-X-closed}
 X(T)\leq C_0\sum_{k\neq0}\norm{\omega_k^{\rm in}}_{H_k^4}
 +C_0\nu^{-5/8}X(T)^2
 +C_0\nu^{-2/3}X(T)Z(T).
\end{equation}

\medskip
\noindent\underline{\bf Estimate of $Z(T)$.} By incompressibility, we have
\[
\begin{aligned}
\partial_y (u_{\neq}^2u_{\neq}^1)_0= \bigl(u_{\neq}^2\partial_yu_{\neq}^1+u_{\neq}^1\partial_yu_{\neq}^2\bigr)_0
 = (u_{\neq}^2\omega_{\neq})_0.
\end{aligned}
\]
Differentiating \eqref{eq:r-equation} in $y$ therefore shows that the residual mean vorticity satisfies
\begin{equation}\label{eq:zeta-equation}
 \partial_t\zeta-\nu\partial_y^2\zeta
 =-\partial_y (u_{\neq}^2\omega_{\neq})_0,
 \quad
 \zeta(0)=0,
 \quad
 \zeta(t,\pm1)=0.
\end{equation}
$L^2$-energy estimate gives
\begin{align*}
 \frac12\norm{\zeta(T)}_2^2
 +\nu\int_0^T\norm{\partial_y\zeta}_2^2\,\,\mathrm{d} t
 &=\int_0^T\int_{-1}^1
 (u_{\neq}^2\omega_{\neq})_0\partial_y\zeta\,\,\mathrm{d} y\,\,\mathrm{d} t\\
 &\leq\frac\nu2\norm{\partial_y\zeta}_{L_t^2L_y^2}^2
 +\frac1{2\nu}
 \norm{ (u_{\neq}^2\omega_{\neq})_0}_{L_t^2L_y^2}^2.
\end{align*}
By the zero-mode convolution identity and \eqref{eq:channel-u2},
\[
 \norm{(u_{\neq}^2\omega_{\neq})_0}_{L_t^2L_y^2}
 \leq\sum_{l\neq0}
 \norm{u_l^2}_{L_t^2L_y^\infty}
 \norm{\omega_{-l}}_{L_t^\infty L_y^2}
 \leq CX(T)^2.
\]
Hence
\begin{equation}\label{eq:channel-Z-closed}
 Z(T)\leq C_0\nu^{-1/2}X(T)^2.
\end{equation}

\medskip
\noindent\underline{\bf Bootstrap.} Choose $\varepsilon_0$ smaller than the constants in Lemma \ref{lem:heat-variation} and Theorem \ref{thm:nonautonomous}.  The mean smallness assumption in \eqref{eq:channel-smallness} is precisely the adiabatic condition \eqref{eq:adiabatic-condition}, after decreasing $\varepsilon_0$ if necessary.

Let $M=4C_0$ and bootstrap 
\begin{equation}\label{eq:channel-X-bootstrap}
 X(T)\leq M\sum_{k\neq0}\norm{\omega_k^{\rm in}}_{H_k^4}.
\end{equation}
Substituting \eqref{eq:channel-Z-closed} into \eqref{eq:channel-X-closed} gives
\begin{equation}\label{eq:channel-X-one-variable}
 X(T)\leq C_0\sum_{k\neq0}\norm{\omega_k^{\rm in}}_{H_k^4}
 +C_0\nu^{-5/8}X(T)^2
 +C_0^2\nu^{-7/6}X(T)^3.
\end{equation}
Using $\sum_{k\neq0}\norm{\omega_k^{\rm in}}_{H_k^4}\leq\varepsilon_0\nu^{5/8}$ in \eqref{eq:channel-X-one-variable}, we obtain
\begin{align*}
 X(T)
 &\leq\left(C_0+C_0M^2\varepsilon_0
 +C_0^2M^3\varepsilon_0^2\nu^{1/12}\right)\sum_{k\neq0}\norm{\omega_k^{\rm in}}_{H_k^4}\\
 &\leq\left(C_0+C_0M^2\varepsilon_0
 +C_0^2M^3\varepsilon_0^2\right)\sum_{k\neq0}\norm{\omega_k^{\rm in}}_{H_k^4}.
\end{align*}
Choose $\varepsilon_0>0$ so small that
\[
 C_0M^2\varepsilon_0+C_0^2M^3\varepsilon_0^2\leq C_0.
\]
Since $M=4C_0$, the preceding estimate improves \eqref{eq:channel-X-bootstrap} to
\[
 X(T)\leq2C_0\sum_{k\neq0}\norm{\omega_k^{\rm in}}_{H_k^4}=\frac M2\sum_{k\neq0}\norm{\omega_k^{\rm in}}_{H_k^4}.
\]
The continuity argument therefore yields $X(T)\leq M\sum_{k\neq0}\norm{\omega_k^{\rm in}}_{H_k^4}$ for every $T>0$. Therefore,
\begin{equation}\label{eq:channel-Z-final}
 Z(T)\leq C_0M^2\nu^{-1/2}\left(\sum_{k\neq0}\norm{\omega_k^{\rm in}}_{H_k^4}\right)^2
 \leq C\varepsilon_0^2\nu^{3/4}.
\end{equation}
The $L_t^\infty L_y^2$ component of \eqref{eq:nonautonomous-estimate} yields
\[
 \sum_{k\neq0}\norm{\omega_k(t)}_2
 \leq C\sum_{k\neq0}\norm{\omega_k^{\rm in}}_{H_k^4}\ee^{-c\nu^{1/2}t}.
\]
Finally, Lemma \ref{lem:heat-variation} and \eqref{eq:channel-Z-final} give the asserted decomposition and the bounds on the mean.  Together with the global smooth solvability, this proves every assertion of Theorem \ref{thm:channel-main}.
\end{proof}

\section*{Declarations}
	\begin{itemize}
		\item \textbf{Acknowledgments.} The author would like to express his sincere gratitude to his supervisor, Professor Wendong Wang, for his valuable guidance, insightful discussions, and continuous support throughout this research.
        \item \textbf{Declaration of AI-assisted writing.} During the preparation of this manuscript, the author used ChatGPT (OpenAI, GPT-5.0) to assist with language editing, improving the clarity of presentation, and preliminary checks of mathematical calculations. The author reviewed the content and takes full responsibility for the mathematical results and the accuracy of the manuscript.
		\item \textbf{Conflict of interest} The author declare that he have no conflict of interest.
		\item \textbf{Data Availability} Data sharing is not applicable to this article as no datasets were generated or analyzed during the current study.
	\end{itemize}

\bibliographystyle{myamsalpha}
\bibliography{Poiseuille_Stability}

\end{document}